\documentclass[11pt]{amsart}
\usepackage[T1]{fontenc}
\usepackage{lmodern,amsmath,amssymb,mathtools,amsthm,amscd}
\usepackage{dsfont}
\usepackage[margin=1.12in]{geometry}
\usepackage{microtype}
\usepackage{xcolor}
\usepackage[colorlinks=true,linkcolor=blue!45!black,citecolor=blue!45!black,urlcolor=blue!55!black]{hyperref}
\allowdisplaybreaks[2]
\hypersetup{pdftitle={Comparison of Lazard ring and diagonal of algebraic cobordism},pdfauthor={Xuyang Chen},pdfsubject={Conditional proofs in intersection theory and motivic homotopy theory}}
\newtheorem{theorem}{Theorem}[section]
\newtheorem{proposition}[theorem]{Proposition}
\newtheorem{lemma}[theorem]{Lemma}
\newtheorem{corollary}[theorem]{Corollary}
\theoremstyle{definition}

\newtheorem{hypothesis}[theorem]{Hypothesis}
\theoremstyle{remark}
\newtheorem{remark}[theorem]{Remark}
\newcommand{\Z}{\mathbb Z}
\newcommand{\Q}{\mathbb Q}
\newcommand{\Fp}{\mathbb F_p}
\newcommand{\A}{\mathbb A}
\newcommand{\Pj}{\mathbb P}
\newcommand{\Spec}{\operatorname{Spec}}
\newcommand{\CH}{\operatorname{CH}}
\newcommand{\SH}{\operatorname{SH}}
\newcommand{\HZ}{\mathrm H\mathbb Z}
\newcommand{\MGL}{\mathrm{MGL}}
\newcommand{\KGL}{\mathrm{KGL}}
\newcommand{\KH}{\mathrm{KH}}
\newcommand{\RHom}{\operatorname{Map}}
\newcommand{\fib}{\operatorname{fib}}
\newcommand{\cofib}{\operatorname{cofib}}
\newcommand{\gr}{\operatorname{gr}}
\newcommand{\colim}{\operatorname*{colim}}

\newcommand{\one}{\mathds{1}}

\newcommand{\Rmot}[3][]{\mathrm R\Gamma^{\A^1}_{#1}(#2,\Z(#3))}
\newcommand{\Rbm}[3][]{\mathrm R\Gamma_{\mathrm{BM}\if\relax\detokenize{#1}\relax\else,#1\fi}(#2,\Z(#3))}
\newcommand{\Filmot}[2][]{\operatorname{Fil}^{#2}_{\A^1\if\relax\detokenize{#1}\relax\else,#1\fi}}
\newcommand{\Filbm}[2][]{\operatorname{Fil}^{#2}_{\mathrm{BM}\if\relax\detokenize{#1}\relax\else,#1\fi}}
\title[Comparison of Lazard ring and diagonal of algebraic cobordism]{Comparison of Lazard ring and diagonal of algebraic cobordism}
\author{Xuyang Chen}
\author{Honghui Ding}
\email{xuyangchen19@fudan.edu.cn}
\date{9 December 2026}
\subjclass[2020]{14C15, 14F42, 19E15, 14B05}
\keywords{Regular local rings, Chow groups, algebraic cobordism, motivic cohomology, resolution of singularities}
\begin{document}
\begin{abstract}
Assuming the projective resolution of singularities and of pairs announced in December 2026, we prove the Claborn--Fossum vanishing
\[
 \CH^j(\Spec R)=0\qquad(j>0)
\]
for excellent regular local rings $R$ with $F$-finite residue fields at all points of positive characteristic, including regular local rings essentially of finite type over $\Z$. We also prove Voevodsky's conjecture that for every regular local ring $R$ the canonical map from the Lazard ring to the geometric diagonal of algebraic cobordism is an isomorphism
\[
 L_*\xrightarrow{\ \sim\ }\bigoplus_{n\in\Z}\pi_{2n,n}(\MGL_R).
\]
\end{abstract}
\maketitle
\tableofcontents

\section{Introduction}

A regular local ring $R$ is a Noetherian local ring whose maximal ideal can be generated by $\dim R$ elements. Although every finite-rank vector bundle on the spectrum of such a ring is trivial, the vanishing of its groups of algebraic cycles is a much subtler question. Put $X=\Spec R$. The group $\CH^j(X)$ is the free abelian group on integral closed subschemes of codimension $j$, modulo the divisors of nonzero rational functions on integral subschemes of codimension $j-1$. In codimension one, vanishing follows from factoriality. Claborn and Fossum ask for vanishing in all positive codimensions \cite[Question~11.2]{CF}.
\begin{equation}\label{eq:CF}
 \CH^j(\Spec R)=0\qquad (j>0).
\end{equation}
They also ask whether
\[
 (j-1)!\,\CH^j(\Spec R)=0\qquad(j>0).
\]
Vanishing implies this factorial annihilation assertion \cite[Question~11.3]{CF}. Vanishing is known in equal characteristic, beginning with Quillen's result for smooth semilocal rings over a field. Gillet and Levine treated the relative smooth case over a discrete valuation ring. Dutta surveys these results, the earlier calculations for polynomial and power series rings, the torsion bounds obtained from Riemann--Roch, and results for certain ramified complete local rings \cite{QuillenK} \cite[\S1.2]{Dutta}.

The second problem comes from stable motivic homotopy theory. In topology, Quillen identified the coefficient ring of complex cobordism with the Lazard ring \cite{Quillen,Lazard}. The latter is the universal coefficient ring for commutative one-dimensional formal group laws: a formal group law is a power series $F(x,y)$ satisfying
\[
 F(x,0)=x,\quad F(x,y)=F(y,x),\quad F(F(x,y),z)=F(x,F(y,z)).
\]
There is a universal such series over a graded polynomial ring
\[
 L_*=\Z[x_1,x_2,\ldots],\qquad \deg x_i=i.
\] In algebraic geometry, Morel and Voevodsky constructed an algebraic counterpart of stable homotopy theory \cite{MV}, and Voevodsky introduced the algebraic cobordism spectrum $\MGL$. Its orientation supplies first Chern classes of line bundles and a formal group law through the identity
\[
 c_1^{\MGL}(\mathcal L\otimes\mathcal M)
 =F_{\MGL}\bigl(c_1^{\MGL}(\mathcal L),c_1^{\MGL}(\mathcal M)\bigr).
\]
The universal property of the Lazard ring gives the coefficient homomorphism \eqref{eq:V}. Voevodsky predicts that it is an isomorphism over every regular local base \cite[Conjecture~1, p.~601]{Voevodsky}. The subscript $R$ denotes the spectrum over $\Spec R$. The stable homotopy group $\pi_{2n,n}(\MGL_R)$ is $\MGL^{-2n,-n}(R)$ in cohomological grading. The Lazard ring has zero components in negative homological degrees.

Levine and Morel developed geometric algebraic cobordism over fields of characteristic zero \cite{LM}; Levine compared that theory with the diagonal of the motivic spectrum \cite{Levine}. The description of slices of $\MGL$ in terms of motivic cohomology, developed by Spitzweck and Hoyois \cite{SpitzSlices,Hoyois,SpitzMixed}, greatly extends the available computations. Historically the characteristic exponent had to be inverted in important parts of the comparison. The recent integral Hopkins--Morel theorem of Bachmann and Hopkins \cite[Theorems 7.2, 7.3, 7.6]{BH} provides the integral slices and establishes the coefficient-ring assertion over fields. The theory of absolute $\A^1$-invariant motivic cohomology constructed by Bachmann, Elmanto and Morrow \cite{BEM}, and the comparison and convergence results of the first author \cite{Chen}, allow these calculations to be used on general finite-dimensional Noetherian bases. These results do not by themselves imply the vanishing of the integral positive diagonal of motivic cohomology on a ramified regular local ring.

We use the following projective resolution hypothesis. Section~\ref{sec:inputs} states the motivic comparison and convergence theorems used for algebraic cobordism.

\begin{hypothesis}[Projective resolution]\label{hyp:res}
Every integral scheme essentially of finite type over $\Z$ admits a projective birational morphism from a regular integral scheme. For such an integral scheme with a nowhere dense closed boundary containing the singular locus, there is a projective birational regular modification on which the reduced inverse image of the boundary is a strict normal-crossing divisor.
\end{hypothesis}
Here a strict normal-crossing divisor on a regular scheme is a reduced divisor with regular components, locally defined by a product of distinct members of a regular system of parameters. We assume the validity of the December 2026 resolution theorems made public by Bhatt and Koll\'ar \cite{Announcement}. The accompanying anonymous exposition supplies Hypothesis~\ref{hyp:res}. Schemes essentially of finite type over $\Z$ are excellent, and their positive-characteristic residue fields are finitely generated over finite fields. A field $k$ of characteristic $p$ is called $F$-finite if $[k:k^p]<\infty$. The positive-characteristic residue fields just described are $F$-finite. The resolution theorem for quasi-excellent schemes with $F$-finite residue fields therefore applies, and the modifications are blowups of coherent ideals, hence projective \cite[Theorem~A and Corollaries~B--C]{Resolution}.

\begin{theorem}[Local Chow groups]\label{thm:CF}
Let $R$ be a regular Noetherian local ring. If every integral closed subscheme of $\Spec R$ admits a projective birational resolution by a regular integral scheme, then \eqref{eq:CF} holds. In particular, under Hypothesis~\ref{hyp:res}, it holds for every regular local ring essentially of finite type over $\Z$. Using the full scope of \cite{Resolution}, it also holds for excellent regular local rings with $F$-finite residue fields at all positive-characteristic points.
\end{theorem}

\begin{theorem}[Algebraic cobordism]\label{thm:V}
Assume Hypothesis~\ref{hyp:res} and the motivic theorems recalled in Section~\ref{sec:inputs}. For every regular local ring $R$, the canonical map
\begin{equation}\label{eq:V}
 L_*\longrightarrow \bigoplus_{n\in\Z}\pi_{2n,n}(\MGL_R)
\end{equation}
is an isomorphism of graded rings. In particular, $\pi_{2n,n}(\MGL_R)=0$ for $n<0$.
\end{theorem}

The proof begins with the vanishing of the fundamental class of a projective local complete intersection morphism of negative virtual relative dimension to a regular local scheme. We prove this in Chow theory and in absolute motivic cohomology. The Chow calculation proves Theorem~\ref{thm:CF}. For algebraic cobordism, we compare filtrations on homotopy $K$-theory and coherent $G$-theory. With support in the reduced special fibre, the graded groups modulo the residue characteristic are concentrated in the same degree on the Borel--Moore side of a normal-crossing model and on the absolute side in the henselian valuation limit. Purity for $K$-theory identifies the total spectra, and birational trace and local detection return the resulting comparison to the arithmetic local ring. Regular-local approximation carries the resulting motivic vanishing to every regular local ring, where the slice calculation gives Theorem~\ref{thm:V}.

\subsection{AI use disclosure}

Various AI models were used in the preparation of this work for ideation,
drafting, and proof-reading. They help the authors to understand partly the recent resolution of singularities results and Jin's recent result. The authors take responsibility for all content.

\section{Motivic notation and foundational inputs}\label{sec:inputs}

We recall the notation used in the proof and state the external results in the forms needed. A scheme is called qcqs if it is quasi-compact and quasi-separated. For such a scheme $X$, $\SH(X)$ denotes the stable motivic homotopy category, obtained from pointed presheaves on smooth $X$-schemes by Nisnevich descent, $\A^1$-homotopy invariance, and stabilization with the simplicial circle and the pointed multiplicative group. We use its stable infinity-category enhancement, with mapping spectra. The tensor unit is $\one_X$ and $\Sigma^{a,b}$ denotes suspension by the motivic sphere of bidegree $(a,b)$, with negative exponents interpreted by inverses. For a motivic spectrum $E$ write
\[
 E(b)[a]=\Sigma^{a,b}E,\qquad
 \pi_{a,b}(E)=[\Sigma^{a,b}\one_X,E]_{\SH(X)},
\]
where the brackets with subscript $\SH(X)$ denote morphisms in the homotopy category. In complexes or ordinary spectra of sections, square brackets on an object denote cohomological shifts. In particular $H^a(C)=\pi_{-a}(C)$ for a spectrum of sections. A spectrum is $m$-connective if its homotopy groups in degrees less than $m$ vanish.

The absolute integral motivic cohomology spectrum of \cite[Theorem 9.3]{BEM} is denoted by $\HZ_X$. Absolute means that for any morphism $f:X\to S$ its pullback satisfies $f^*\HZ_S\simeq\HZ_X$, with compatible identifications. The same notation applies to $\MGL$ and $\KGL$. Set
\[
 \Rmot{X}{j}=\RHom_{\SH(X)}(\one_X,\HZ_X(j)),\qquad
 H^{a,j}(X)=H^a(\Rmot{X}{j}).
\]
For a ring $R$ the argument $R$ in this notation means $\Spec R$. These are the $\A^1$-invariant motivic groups of \cite{BEM}; they are not defined to be Bloch's higher Chow groups on general ramified arithmetic schemes. The notation $C/p$ means derived reduction, defined by the cofiber sequence
\[
 C\xrightarrow{p} C\longrightarrow C/p\longrightarrow C[1].
\]
For any integer $a$, this gives the short exact sequence
\[
 0\longrightarrow H^a(C)/p\longrightarrow H^a(C/p)
 \longrightarrow H^{a+1}(C)[p]\longrightarrow0,
\]
where $[p]$ on a group denotes the subgroup killed by $p$. The relevant orientation of $\HZ$ is additive. Its first Chern class is written $c_1(\mathcal L)\in H^{2,1}(X)$ for a line bundle $\mathcal L$.

\subsection{Effective covers and slices}
The $j$-effective subcategory of $\SH(X)$ is the localizing stable subcategory generated by $\Sigma^{2j,j}$ of suspension spectra of smooth $X$-schemes. Here localizing means closed under colimits, suspensions and cofibers. Its inclusion has a right adjoint; the resulting endofunctor is the effective cover $f_j$. Its counit gives the decreasing tower $f_{j+1}E\to f_jE$, and the cofiber is called the $j$th slice $s_jE$. A tower is complete if its inverse limit as $j\to+\infty$ is zero, and exhaustive if its colimit in the other direction recovers the spectrum under consideration.

The spectrum $\KGL_X$ represents Weibel's homotopy $K$-theory $\KH(X)$, the $\A^1$-invariant version of algebraic $K$-theory. On regular Noetherian schemes this agrees with Quillen $K$-theory \cite{QuillenK,BEM}. Bott periodicity is the equivalence $\KGL(1)[2]\simeq\KGL$. In particular, a slice is specified by the cofiber sequence
\[
 f_{j+1}E\longrightarrow f_jE\longrightarrow s_jE
 \longrightarrow f_{j+1}E[1].
\]
We use the following consequences of \cite[Theorems 4.39, 9.3 and Corollary 9.5]{BEM}:
\begin{enumerate}
\item The effective covers of $\KGL$ commute with pullback from $\Spec\Z$. The slice $s_j\KGL$ is $\HZ(j)[2j]$, compatibly with the Bott maps and multiplicative structures. In particular, $f_{j-r}\KGL(r)[2r]\simeq f_j\KGL$ for all integers $j,r$.
\item The spectrum of sections of $f_j\KGL_X$ is $(j-D)$-connective if $X$ is Noetherian of dimension at most $D$. The filtration is complete and exhaustive, with graded term $\Rmot{X}{j}[2j]$.
\item Absolute motivic complexes have negative weights zero, weight zero $R\Gamma_{\mathrm{cdh}}(X,\Z)$, and satisfy cdh descent and continuity under filtered affine limits \cite[Corollaries 9.2, 9.12 and Theorem 9.3]{BEM}. The cdh topology is generated by Nisnevich coverings and abstract blowup squares (proper morphisms which are isomorphisms away from a closed subscheme, together with that subscheme). A Nisnevich covering is an \'etale covering which admits a residue-field preserving lift of each point.
\end{enumerate}
In particular $H^{0,0}(X)$ is the group of locally constant integer-valued functions: this presheaf is already a cdh sheaf in degree zero, because locally constant functions descend under surjective proper maps and surjective families of \'etale maps. On a connected scheme this group is $\Z$.

The integral Hopkins--Morel and slice theorems \cite[Theorems 7.2, 7.3]{BH} identify
\begin{equation}\label{eq:sliceMGL}
 s_q\MGL_X\simeq \HZ_X(q)[2q]\otimes_\Z L_q\qquad(q\geq 0),
\end{equation}
compatibly with pullback, the orientation, and the Lazard action. The tensor with $L_q$ means the finite direct sum described by this free abelian group. The negative slices vanish by effectiveness. The field-level coefficient map is an integral isomorphism by \cite[Theorem~7.6]{BH}. If $X$ is Noetherian of finite Krull dimension $d$, the finite-dimensional part of the first author's convergence theorem gives
\begin{equation}\label{eq:MGLconvergence}
 \pi_{a,b}(f_q\MGL_X)=0\qquad\text{for }q\geq\max\{0,b\}\text{ and }q>a-b+2d.
\end{equation}
We use this bound for a fixed bidegree and each finite-dimensional base separately \cite[Theorem~1.5]{Chen}.

\subsection{Purity transformations and fundamental classes}\label{sub:purity}
For a separated finite-type morphism $f:X\to S$, the six operations include the ordinary inverse image $f^*$, its right adjoint $f_*$, the exceptional direct image $f_!$, and its right adjoint $f^!$. The adjunctions are $f^*\dashv f_*$ and $f_!\dashv f^!$, and for proper $f$ the two direct images agree. The localization triangle for a closed immersion $i:Z\hookrightarrow X$ with complementary open $u:U\hookrightarrow X$ is
\[
 i_*i^!E\longrightarrow E\longrightarrow u_*u^*E\longrightarrow i_*i^!E[1].
\] We use it also after taking sections. The resulting fibre of the restriction map is called the spectrum of sections with support in $Z$.

A smoothable local complete intersection (lci) morphism is one which factors as a regular closed immersion followed by a smooth morphism. A regular immersion is locally defined by a regular sequence. If $f$ is factored as
\[
 X\xrightarrow{i} P\xrightarrow{q} S,
 \qquad i\text{ regular},\quad q\text{ smooth},
\]
its virtual tangent class is $[i^*T_{P/S}]-[N_{X/P}]\in K_0(X)$. Its rank $r=\dim(q)-\operatorname{codim}(i)$ is the virtual relative dimension. For an oriented coefficient spectrum $E$, the purity transformation associated with this class has the form
\begin{equation}\label{eq:purity}
 f^*E(r)[2r]\longrightarrow f^!E.
\end{equation}
It exists without the assertion that it is an equivalence. The orientation supplies the Thom isomorphism used to replace the virtual bundle by the indicated shift. We use the construction for oriented modules as well. The necessary composition, projection, base-change, self-intersection, and projective pushforward formulas are those of D\'eglise, Jin and Khan \cite[Theorem 3.3.2, \S\S2.5, 4.2, 4.3.5]{DJK}. In particular, for a projective lci morphism of virtual relative dimension $r$, the cohomological Gysin map, denoted $f_{\mathrm{Gys}}$, sends $H^{a,b}(X)$ to $H^{a-2r,b-r}(S)$. It is obtained using \eqref{eq:purity} and the proper counit. For example, for $\alpha\in H^{a,b}(S)$ and $\beta\in H^{a',b'}(X)$ the projection formula is
\[
 f_{\mathrm{Gys}}(f^*\alpha\cdot\beta)=\alpha\cdot f_{\mathrm{Gys}}(\beta).
\]
The Gysin image $f_{\mathrm{Gys}}(1_X)\in H^{-2r,-r}(S)$ is called the fundamental class of the morphism. For a Cartier divisor it is the first Chern class of the associated line bundle. We distinguish the Gysin map from the functor $f_!$.

Purity is the assertion that \eqref{eq:purity} is an equivalence. We use the following known cases only:
\begin{enumerate}
\item smooth purity, for any motivic spectrum with the appropriate Thom twist;
\item integral purity for $\KGL$ under regular smoothable lci morphisms \cite[Theorem 13.6.3]{CD};
\item integral purity for $\HZ$ at the closed point of a mixed-characteristic Dedekind scheme. Here the Spitzweck spectrum agrees with $s_0\KGL$ and with the absolute $\HZ$ used in this paper. For the closed immersion $\Spec\Fp\hookrightarrow\Spec\Z$, Taylor states the purity transformation directly for $s_0\KGL$. It gives the corresponding formula over $\Spec\Z_{(p)}$ by restriction \cite[Corollary~8.4]{FS} \cite[Remark~4.14 and Theorem~9.3]{BEM} \cite[Theorem~4.16]{Taylor};
\item purity for cellular spectra after inverting the residual characteristics. A cellular spectrum is generated by motivic spheres under the stable colimit operations. For a closed immersion between regular Noetherian schemes, let $\mathcal P$ be a set of primes containing every positive residue characteristic of the ambient scheme. Jin proves purity for the sphere spectrum after inverting $\mathcal P$, and obtains purity for cellular spectra with the same primes inverted, in particular for $\HZ[\mathcal P^{-1}]$. On a regular scheme over $\Spec\Z_{(p)}$ one may take $\mathcal P=\{p\}$. The relative form for regular smoothable lci morphisms follows by factoring into a regular immersion and a smooth morphism \cite[Theorem~1.4 and Corollary~1.5]{Jin}.
\end{enumerate}

\subsection{The finite-coefficient comparisons}\label{sub:finite}
Two consequences of the motivic comparison theorems are used. First, for an essentially smooth local scheme $T$ over a perfect field of characteristic $p$, and an integer $w\geq 0$,
\begin{equation}\label{eq:GL}
 \Rmot{T}{w}/p\simeq R\Gamma_{\mathrm{Zar}}(T,\Omega^w_{\log})[-w].
\end{equation}
Here $\Omega^w_{\log}$ is the sheaf generated additively by logarithmic differential forms $d\log u_1\wedge\cdots\wedge d\log u_w$ of units. This is the Geisser--Levine comparison \cite[Theorems 8.3--8.4]{GL}, together with the classical comparison of absolute motivic cohomology over a field \cite[\S\S4, 6--7]{BEM}. It has the same sheaf description on smooth finite-type schemes over the perfect field. On a local scheme, sections of Zariski sheaves are exact (every open neighbourhood of the closed point is the whole scheme). Hence \eqref{eq:GL} is concentrated in cohomological degree $w$. Negative weights are zero.

Second, if $V$ is a henselian valuation ring of mixed characteristic $(0,p)$, then
\begin{equation}\label{eq:Val}
 \begin{gathered}
 \Rmot{V}{j}/p,\ \Rmot{V[1/p]}{j}/p\in D^{\leq j},\\
 H^a(\Rmot{V}{j}/p)\longrightarrow H^a(\Rmot{V[1/p]}{j}/p)\\
 \text{is an isomorphism for }a<j\text{ and injective for }a=j.
 \end{gathered}
\end{equation}
A valuation ring is a domain $V$ such that either $u$ or $u^{-1}$ belongs to $V$ for each nonzero element of its fraction field. It is henselian if simple residue roots of monic polynomials lift to roots in $V$. The finite-coefficient cdh comparison, together with the identification of cdh motivic and absolute motivic complexes, identifies the two complexes in \eqref{eq:Val} as follows. On $V$ take the truncation through degree $j$ of the syntomic complex. On $V[1/p]$ take the same truncation of $R\Gamma_{\mathrm{\acute et}}(V[1/p],\mu_p^{\otimes j})$, where $\mu_p$ is the \'etale sheaf of $p$th roots of unity. Both evaluations are on henselian valuation rings, which are local objects for the cdh topology. Nisnevich covers split there. A proper cdh cover has a residue-field-preserving lift of the generic point, which extends by the valuative criterion. The syntomic-to-\'etale map before truncation has cofiber with cohomology in degrees at least $j$. Its comparison of truncations thus gives \eqref{eq:Val}, where $D^{\leq j}$ denotes cohomology concentrated in degrees at most $j$ \cite[Theorem~7.16 and Corollary~7.20]{BEM} \cite[Theorem~3.6 and Corollary~3.7]{Chen}.

We also use the nonnegative cohomological bound for $\Rmot{X}{j}/p$ on qcqs schemes, via the same cdh-to-absolute identification \cite[Lemma~7.31]{BEM}. For the valuation rings constructed in Section~\ref{sec:descent}, the syntomic-to-\'etale range also follows from the comparison on the regular $p$-torsion-free stages. Derived global sections preserve the cofiber's lower cohomological bound, and the finite-coefficient functors commute with the filtered affine limit \cite[Theorem~1.8]{BM}; see also \cite[Theorem~C]{BK}.

\section{Vanishing of projective fundamental classes over a local base}\label{sec:move}

We prove a geometric statement which serves both conjectures. For a scheme of finite type over a regular local base, Chow homology is graded by the dimension function induced by that base, normalized so that the base has dimension $d$. We use the usual projective pushforward, Chern class operators, and the projective bundle formula on Chow homology \cite{Fulton}. This convention agrees with codimension grading on the regular base. It also gives the usual fundamental cycle of a projective lci scheme of constant virtual relative dimension: multiplicities are lengths at generic points. All dimension computations below use the dimension formula over the universally catenary regular local base.

\begin{theorem}[Projective moving theorem]\label{thm:move}
Let $R$ be a regular Noetherian local ring and $f:W\to X=\Spec R$ a projective lci morphism of constant virtual relative dimension $-j$, where $j>0$. Then
\[
 f_*[W]=0\text{ in }\CH^j(X),\qquad
 f_{\mathrm{Gys}}(1_W)=0\text{ in }H^{2j,j}(X).
\]
No regularity of $W$ is required.
\end{theorem}
\begin{proof}
Write $b(W)$ for the dimension of its fibre over the closed point of $X$, with value $-\infty$ for the empty fibre. Projectivity over a local scheme implies that $W$ is empty if its closed fibre is empty. We induct on $b(W)$, simultaneously over all regular Noetherian local rings. The empty scheme gives the initial case.

Choose a closed embedding $i:W\hookrightarrow P=\Pj_X^N$. It is a regular immersion of codimension $c=N+j>N$: the lci criterion for a smooth ambient embedding is independent of the embedding \cite[\S37.62]{Stacks}. Blow up this immersion,
\[
 \rho:B=\operatorname{Bl}_W P\longrightarrow P,
 \qquad e:E\hookrightarrow B,
 \qquad q:E\longrightarrow W.
\]
The exceptional divisor is the projectivization of the rank-$c$ normal bundle and its normal line bundle in $B$ is $\mathcal O_E(-1)$ \cite[Lemma~42.59.11]{Stacks}. To verify that the blowup is lci over $P$ of virtual relative dimension zero, take an affine open $\Spec A$ of $P$ where the center has regular sequence $(a_1,\ldots,a_c)$. The chart with exceptional generator $a_i$ has presentation
\[
 \Spec\frac{A[u_\ell\mid 1\leq\ell\leq c,\ \ell\ne i]}
 {(a_\ell-a_i u_\ell\mid \ell\ne i)}.
\]
After inverting $a_i$, the equations solve for the $u_\ell$ and form a regular sequence. At a prime containing $a_i$ and the equations, adjoining $a_i$ to them gives the ideal $(a_1,\ldots,a_c)$. This ideal has height $c$ in the regular local ambient ring. Its displayed generators form a regular sequence there, with $a_i$ last. In particular, $a_i$ is a nonzerodivisor in the quotient, which therefore embeds in $A[1/a_i]$ with image $A[a_\ell/a_i\mid\ell\ne i]$. This verifies the chart presentation and its regular immersion into relative affine $(c-1)$-space. Hence $B$ is Cohen--Macaulay and $B\to P$ has virtual relative dimension zero, including when $W$ is singular. For $c=1$ this is the identity blowup of a Cartier divisor.

For sufficiently large $M$, the line bundle
\[
 \mathcal L=\rho^*\mathcal O_P(M)\otimes\mathcal O_B(-E)
\]
is generated by finitely many global sections $s'_1,\ldots,s'_m$. This follows from relative ampleness of the exceptional ideal and ampleness of $\mathcal O_P(1)$ over the affine base. For now suppose the residue field is infinite. Choose successively $c$ global sections of $\mathcal L$ whose restrictions are nonzerodivisors on the preceding zero loci, and which do not vanish identically on any component of their closed fibres. To justify the choice, each associated point of a preceding zero locus has a closure meeting the closed fibre by projectivity. Choose a closed point in each of these intersections and one on each irreducible component of the closed fibre. At any one of the selected closed points $z$, evaluation gives a nonzero $k$-linear map
\[
 k^m\longrightarrow \mathcal L\otimes\kappa(z),\qquad
 (\lambda_1,\ldots,\lambda_m)\longmapsto\sum_{i=1}^m\lambda_i s'_i(z).
\]
The prohibited coefficients lie in its kernel, a proper linear subspace of $k^m$. Over an infinite field the finite union cannot exhaust the vector space. Lift coefficients to $R$. Nonvanishing at the chosen specialization implies nonvanishing at the associated point or generic point in question. Writing $T_0=B$ and $T_i=V(s_i|_{T_{i-1}})$, we thus obtain
\[
 T_c\hookrightarrow T_{c-1}\hookrightarrow\cdots\hookrightarrow T_1\hookrightarrow B,
 \qquad b(T_i)\leq b(T_{i-1})-1
\]
whenever $T_{i-1}$ is nonempty. Each nonempty immersion in this sequence is an effective Cartier divisor.

Let $T$ be the common zero locus (possibly empty), and $f_T:T\to X$ its structure morphism. It is projective lci of virtual relative dimension $N-c=-j$. Since the exceptional divisor has relative dimension $c-1$ over $W$ and its complement is contained in $P$, we have
\[
 b(B)\leq\max\{N,b(W)+c-1\},\qquad
 b(T)\leq\max\{-j,b(W)-1\}<b(W).
\]
A negative bound means an empty fibre. By induction the two fundamental classes pushed forward from $T$ vanish.

We compare the two pushforwards by an explicit calculation on the blowup. Write
\[
 x=c_1(\rho^*\mathcal O_P(M)),\qquad
 v=c_1(\mathcal O_B(E)),\qquad h=c_1(\mathcal O_E(1)).
\]
These three symbols are used only in the following computation. In Chow homology Chern classes act on cycles, whereas in $\HZ$-cohomology they are cohomology classes. The additive formal group law gives $c_1(\mathcal L)=x-v$. Since the sections cut out a regular immersion, the two expressions for its fundamental class are
\begin{align*}
 [T]&=(x-v)^c\cap[B]
 =\sum_{a=0}^{c}(-1)^a\binom ca x^{c-a}v^a\cap[B],\\
 (T\hookrightarrow B)_{\mathrm{Gys}}(1_T)&=(x-v)^c
 =\sum_{a=0}^{c}(-1)^a\binom ca x^{c-a}v^a.
\end{align*}
The identity $e^*v=-h$ and the projection formula give, for $a\geq1$,
\begin{align*}
 v^a\cap[B]&=e_*\bigl((-h)^{a-1}\cap[E]\bigr),\\
 v^a&=e_{\mathrm{Gys}}\bigl((-h)^{a-1}\bigr).
\end{align*}
Projective bundle integration along $q:E=\Pj_W(N_{W/P})\to W$ satisfies
\[
 q_*(h^{a-1}\cap[E])=\begin{cases}0&1\leq a<c,\\{}[W]&a=c,\end{cases}
 \qquad
 q_{\mathrm{Gys}}(h^{a-1})=\begin{cases}0&1\leq a<c,\\1_W&a=c.\end{cases}
\]
In motivic cohomology this follows from the oriented projective bundle formula, the additive orientation and vanishing of negative weights; the top coefficient is normalized by integration on projective space. The formula applies even if $W$ is singular.

Now $\rho e=iq$ and $e^*x=q^*i^*c_1(\mathcal O_P(M))$. Thus, for $1\leq a\leq c$,
\begin{align*}
 \rho_*(x^{c-a}v^a\cap[B])
 &=(-1)^{a-1}i_*\bigl(i^*c_1(\mathcal O_P(M))^{c-a}
       \cap q_*(h^{a-1}\cap[E])\bigr),\\
 \rho_{\mathrm{Gys}}(x^{c-a}v^a)
 &=(-1)^{a-1}i_{\mathrm{Gys}}\bigl(i^*c_1(\mathcal O_P(M))^{c-a}
       q_{\mathrm{Gys}}(h^{a-1})\bigr).
\end{align*}
The term $a=0$ vanishes in both expressions even before pushforward, because $x^c=0$ by the projective bundle relation on $\Pj_X^N$ and $c>N$. All terms with $1\leq a<c$ vanish after pushforward. The coefficient of the remaining term is
\[
 (-1)^c(-1)^{c-1}=-1.
\]
It follows that $\rho_*[T]=-i_*[W]$ and that the motivic Gysin image of $1_T$ in $P$ is $-i_{\mathrm{Gys}}(1_W)$. Composing with the projection $P\to X$ yields
\begin{equation}\label{eq:move}
 f_{T*}[T]=-f_*[W],\qquad f_{T,\mathrm{Gys}}(1_T)=-f_{\mathrm{Gys}}(1_W).
\end{equation}
This proves the induction step over infinite residue fields. In the Chow computation only Chow homology and Chern operators have been used; there is no appeal to a Chow intersection ring on a singular blowup.

For a finite residue field, fix any prime $\ell$. A monic lift to $R$ of the irreducible polynomial for a finite residue field extension of degree $m$ defines a finite free local \'etale extension of rank $m$. It is local since its reduction is a field and \'etale since the derivative is a unit. At each step of choosing a section, the finite list of closed points used above may be replaced by all geometric points above it. Their number is bounded independently of the extension of the residue field, since the original points are finite over the residue field. Every component and associated point after this finite \'etale extension lies over an original one, and its closure maps onto the original closure; the selected points therefore still detect the required nonvanishing. For a sufficiently large extension of degree prime to $\ell$, the union of the finitely many proper linear subspaces cannot cover the coefficient space (each proper subspace has at most the $1/|k'|$ fraction of the vectors). Choose one section, then repeat the argument over the resulting finite \'etale local base. After finitely many steps all sections exist over a finite \'etale local extension of rank $m_\ell$ prime to $\ell$. Closed-fibre dimensions are unchanged by finite field extension. The simultaneous induction and \eqref{eq:move} now give the desired vanishing after this base change. In Chow homology, finite flat pullback followed by pushforward multiplies by the rank. In motivic cohomology, the projection and finite \'etale degree formulas give the same identity; the Gysin image of the unit is the rank, as is seen in weight zero after splitting the extension at the generic point over a separable closure. If $u:X'\to X$ denotes the resulting finite \'etale map, the transfer identities are
\[
 u_*u^*(f_*[W])=m_\ell f_*[W],\qquad
 u_{\mathrm{Gys}}u^*(f_{\mathrm{Gys}}(1_W))=m_\ell f_{\mathrm{Gys}}(1_W).
\]
The left sides vanish, so both original classes are killed by $m_\ell$. As $\ell$ varies, the ideal generated by the integers $m_\ell$ is not contained in any prime ideal of $\Z$; it is therefore the unit ideal. Both classes vanish integrally, completing the induction.
\end{proof}

\begin{proof}[Proof of Theorem~\ref{thm:CF}]
For an integral closed subscheme $Z\subset X$ of codimension $j>0$, take the assumed projective birational resolution $W\to Z$ with $W$ integral regular. Its composite with the closed immersion of $Z$ into $X$ is projective lci of virtual relative dimension $-j$: a projective embedding has regular source and regular ambient scheme, so is a regular immersion, and the dimension formula gives codimension $N+j$. Theorem~\ref{thm:move} makes the Chow pushforward zero. Its value is $[Z]$ by birationality. These classes generate $\CH^j(X)$, proving the assertion. The applicability of the resolution hypothesis in the stated cases was explained in the introduction.
\end{proof}

The rest of the paper is concerned with Theorem~\ref{thm:V}. It suffices to establish the vanishing of the positive motivic diagonal; it would be circular to assume that Chow theory already computes that diagonal over ramified regular local rings.

\section{Two filtrations and their fundamental-class comparison}\label{sec:filtration}

Fix a prime $p$ and $S=\Spec\Z_{(p)}$. Let $f:X\to S$ be regular integral, flat and separated of finite type, and put $r=\operatorname{trdeg}_{\Q}k(X)$. The virtual relative dimension of the structural morphism is $r$. The morphism is smoothable lci locally on $X$, and in the applications we take quasi-projective neighbourhoods or projective schemes over affine local bases, where it is smoothable lci globally. Its factorization into a closed immersion into a smooth $S$-scheme exists by quasi-projectivity, and the immersion is regular by regularity of both schemes. The same assertions apply to the essentially finite-type local schemes we use, interpreted by restriction from finite-type neighbourhoods. We use standard continuity of motivic homotopy theory under filtered affine limits, and smooth base change for exceptional inverse images along opens and \'etale maps \cite[Appendix A]{Hoyois}; in particular all constructions on a localization are the filtered colimits over its finite-type open neighbourhoods. A finite diagram of projective lci morphisms over such a localization can be spread out to a neighbourhood. This permits the use of the six operations below without a six-functor formalism for arbitrary non-Noetherian valuation schemes.

Define the normalized Borel--Moore motivic complex (a cohomological indexing of sections of the exceptional inverse image, rather than ordinary motivic cohomology on $X$) by
\begin{equation}\label{eq:Bdef}
 \Rbm{X}{j}=\RHom_{\SH(X)}(\one_X,f^!\HZ_S(j-r))[-2r].
\end{equation}
The fundamental class of $f$ defines $\gamma_{X,j}:\Rmot{X}{j}\to \Rbm{X}{j}$. This is the cohomology-to-Borel--Moore comparison, not asserted yet to be an equivalence. This normalization is fixed by the slice computation below. It is consistent with the Borel--Moore filtration on coherent $G$-theory of \cite[\S3]{Taylor}. Coherent $G$-theory is the $K$-theory of coherent sheaves; on regular schemes it agrees with vector-bundle $K$-theory. We shall not need Taylor's full identification of the normalized Borel--Moore groups with higher Chow groups in order to prove the diagonal vanishing.

Define the absolute motivic filtration and the normalized Borel--Moore filtration by
\begin{align}
 \Filmot{j}(X)&=\RHom_{\SH(X)}(\one_X,f^*f_j\KGL_S),\\
 \Filbm{j}(X)&=\RHom_{\SH(X)}(\one_X,f^!f_{j-r}\KGL_S).
\end{align}
Their graded spectra, meaning the cofibers of successive stages, are
\begin{equation}\label{eq:graded}
 \begin{aligned}
 \gr^j\!\operatorname{Fil}_{\A^1}(X)&\simeq\Rmot{X}{j}[2j],\\
 \gr^j\!\operatorname{Fil}_{\mathrm{BM}}(X)&\simeq\Rbm{X}{j}[2j].
\end{aligned}
\end{equation}
For the second formula, apply the exact functor $f^!$ to $s_{j-r}\KGL_S=\HZ_S(j-r)[2(j-r)]$ and then take sections. Thus the degree of $\pi_t$ of either graded spectrum is cohomological degree $2j-t$ in the indicated normalized complex.

\begin{lemma}[Filtered fundamental class]\label{lem:filtered}
There is a comparison of these filtrations, inducing $\gamma_{X,j}[2j]$ on the graded spectra, and an equivalence on their total spectra. For an \'etale map or projective birational morphism $g:Y\to X$ between regular integral schemes, it commutes, up to homotopy, with ordinary pullback on the absolute filtration and the normalized lci Gysin pullback on the Borel--Moore filtration.
\end{lemma}
\begin{proof}
The orientation $\MGL_S\to\KGL_S$ factors through the effective cover in degree zero. Since tensoring an effective spectrum with a $j$-effective spectrum preserves $j$-effectivity, the $\MGL$-action on $\KGL$ lifts to its effective covers by the adjunction defining $f_j$. These lifts are compatible with the transition maps: the space of lifts of each action diagram through the right adjoint is contractible by its universal property. Equivalently, use the multiplicative filtration in \cite[Theorems 4.39, 9.3]{BEM}. The Bott equivalences $f_{j-r}\KGL_S(r)[2r]\simeq f_j\KGL_S$ are maps of oriented modules. Apply the natural purity transformation \eqref{eq:purity} with coefficient $f_{j-r}\KGL_S$ and this oriented Thom identification. It gives the composite
\[
 f^*f_j\KGL_S\simeq f^*(f_{j-r}\KGL_S)(r)[2r]
 \longrightarrow f^!f_{j-r}\KGL_S.
\]
For consecutive indices these composites form the commutative square
\[
\begin{CD}
 f^*f_{j+1}\KGL_S @>>> f^!f_{j+1-r}\KGL_S\\
 @VVV @VVV\\
 f^*f_j\KGL_S @>>> f^!f_{j-r}\KGL_S.
\end{CD}
\]
Indeed, the purity transformation is natural in its coefficient spectrum \cite[\S2.5]{DJK}. On $s_j\KGL_S$, the action of $f_0\KGL_S$ factors through $s_0\KGL_S=\HZ_S$ by multiplicativity of the filtration. The induced orientation on $\HZ_S$ is the additive one. On projective space a normalized orientation in degree $(2,1)$ has linear coefficient $1$, and the coefficient of a power $c_1(\mathcal O(1))^m$ for $m>1$ lies in $H^{2-2m,1-m}(S)=0$. With this identification and the Bott equivalence, applying cofibers to the square gives the $\HZ$ purity transformation
\[
 f^*\HZ_S(j)[2j]\longrightarrow f^!\HZ_S(j-r)[2j-2r].
\]
Taking sections identifies it with the comparison in weight $j$, shifted by $2j$, as claimed in \eqref{eq:graded}.

On total spectra the map is the purity transformation for $\KGL$ and is an equivalence by its integral purity on regular schemes. A projective birational morphism between regular integral schemes, or an \'etale morphism, is lci of virtual relative dimension zero. For the projective morphism this follows from the regular ambient embedding and the dimension formula. The function-field transcendence degree $r$ does not change. Applying its purity transformation to the coefficient $f^!f_{j-r}\KGL_S$ gives the map
\[
 g^* f^! f_{j-r}\KGL_S\longrightarrow
 g^! f^! f_{j-r}\KGL_S\simeq (fg)^! f_{j-r}\KGL_S.
\]
Taking sections after ordinary pullback gives the Gysin pullback on the Borel--Moore filtration. Transitivity of fundamental classes \cite[Theorem 3.3.2]{DJK}, and naturality of the oriented module action, identify the composite with the purity transformation for $fg$. This proves the asserted commutativity.
\end{proof}

\begin{remark}[Scope of the functoriality]\label{rem:coherence}
We only need maps of the individual towers and the compatibility on their exact couples (the groups and maps from the long exact sequences of consecutive stages) for each transition in a sequence. We do not require a homotopy-coherent contravariant functor for all smoothable lci morphisms on all schemes. In particular, the qualification in \cite[Remark 2.5.5]{DJK} about such a functor does not affect the argument. One may choose the maps of successive towers individually and work with their homotopy groups and exact couples. All identities of maps between individual spectra are the natural purity, composition, and counit identities. For a fixed structural morphism the defect is the cofiber of an actual map of motivic spectra; its restriction to the small Nisnevich site is a sheaf of spectra by smooth base change. We use this sheaf in Section~\ref{sec:descent}.
\end{remark}

For any closed subset $Z\subseteq X$ write $\Rmot[Z]{X}{j}$ and $\Rbm[Z]{X}{j}$ for the fibres of restriction to $X\setminus Z$, and similarly $\Filmot[Z]{j},\Filbm[Z]{j}$ for the fibres of the filtered stages. These are unchanged on replacing $Z$ by its reduction. For example, the absolute motivic complex with support occurs in the triangle
\[
 \Rmot[Z]{X}{j}\longrightarrow \Rmot{X}{j}\longrightarrow \Rmot{X\setminus Z}{j}
 \longrightarrow \Rmot[Z]{X}{j}[1].
\]
There is an identical triangle for the Borel--Moore complexes. Taking fibres commutes with cofibers in a stable category, so the graded pieces of the supported filtrations are
\[
 \begin{aligned}
 \gr^j\!\operatorname{Fil}_{\A^1,Z}(X)&\simeq \Rmot[Z]{X}{j}[2j],\\
 \gr^j\!\operatorname{Fil}_{\mathrm{BM},Z}(X)&\simeq \Rbm[Z]{X}{j}[2j].
\end{aligned}
\] The comparison of Lemma~\ref{lem:filtered} applies with supports preserved by the morphism. Its total map is an equivalence for the supported spectra as well, by localization and purity for $\KGL$ on the two regular schemes.

\section{Concentration of the filtrations with special-fibre support}\label{sec:support}

Let $R$ be a regular local ring essentially of finite type and flat over $S$, $X=\Spec R$, $Z=V(p)$ and $U=X[1/p]$. Suppose that the reduced special fibre is a strict normal-crossing divisor. At the closed point there is then an expression
\begin{equation}\label{eq:snc}
 p=u t_1^{e_1}\cdots t_s^{e_s},
\end{equation}
where $u$ is a unit, the $t_i$ belong to a regular system of parameters and the $e_i$ are positive integers. They are not required to be prime to $p$. If $Z$ is empty, the supported complexes are zero; otherwise use the following calculation.

\begin{proposition}[Borel--Moore supports]\label{prop:BMconc}
For all $j$, the spectrum $\Rbm[Z]{X}{j}/p$ has cohomology only in degree $j+1$. It is zero for $j\leq 0$.
\end{proposition}
\begin{proof}
Write $Z_i=V(t_i)$ and $Z_I=\bigcap_{i\in I}Z_i$ for a nonempty index set $I$ of cardinality $c$. This is a regular local scheme of characteristic $p$, essentially smooth over $\Fp$, and of codimension $c$ in $X$. Let $i_I$ denote its inclusion. By the localization triangle and transitivity of exceptional inverse images,
\[
 \Rbm[Z_I]{X}{j}=\RHom_{\SH(Z_I)}(\one_{Z_I},(fi_I)^!\HZ_S(j-r))[-2r].
\]
The structural morphism $fi_I$ factors through the closed point of $S$. Its smooth part over $\Fp$ has relative dimension $r+1-c$, and the closed-point inclusion into $S$ satisfies integral Dedekind purity. More explicitly, the relative purity equivalence for the structural morphism of $Z_I$ reads
\[
 (fi_I)^!\HZ_S\simeq
 \HZ_{Z_I}(r+1-c-1)[2(r+1-c-1)]
 =\HZ_{Z_I}(r-c)[2(r-c)].
\]
Consequently
\begin{equation}\label{eq:intersections}
 \Rbm[Z_I]{X}{j}\simeq \Rmot{Z_I}{j-c}[-2c].
\end{equation}
This formula uses purity for the structural map of $Z_I$, not purity of $i_I$ in $X$. The Geisser--Levine comparison \eqref{eq:GL} implies that the right side modulo $p$ has cohomology only in degree $(j-c)+2c=j+c$. It vanishes if $j<c$.

For two closed subsets $Z',Z''$, the Mayer--Vietoris triangle for supports has the form
\[
 \Rbm[Z'\cap Z'']{X}{j}\to \Rbm[Z']{X}{j}\oplus \Rbm[Z'']{X}{j}
 \to \Rbm[Z'\cup Z'']{X}{j}.
\]
Iterating this triangle gives the alternating diagram of intersections, with a summand for each nonempty $I\subseteq\{1,\ldots,s\}$ and maps given by inclusions of supports. For instance, for three components it has the form
\[
 \Rbm[Z_{123}]{X}{j}\longrightarrow
 \bigoplus_{a<b} \Rbm[Z_{ab}]{X}{j}\longrightarrow
 \bigoplus_a \Rbm[Z_a]{X}{j},
\]
where the subscripts $ab$ and $123$ denote intersections. Its total cofiber computes the complex supported on their union. In general the finite filtration of the union-support complex has successive terms
\[
 \bigoplus_{|I|=c}\Rbm[Z_I]{X}{j}[c-1],\qquad 1\leq c\leq s.
\] After reduction modulo $p$ every such term has cohomology only in degree $j+c-(c-1)=j+1$. Extensions of complexes concentrated in one degree are concentrated in that degree. If $j\leq0$, all the intersection terms are zero. The calculation depends only on the reduced divisor, so no multiplicity in \eqref{eq:snc} enters it.
\end{proof}

\begin{proposition}[Valuation supports]\label{prop:Valconc}
For a henselian valuation ring $V$ of mixed characteristic $(0,p)$, the fibre
\begin{equation}\label{eq:valfiber}
 \fib(\Rmot{V}{j}/p\longrightarrow \Rmot{V[1/p]}{j}/p)
\end{equation}
has cohomology only in degree $j+1$ and is zero for negative weights.
\end{proposition}
\begin{proof}
For nonnegative weights, put $U=\Spec V[1/p]$. The long exact sequence of the supported complex gives
\begin{align*}
 H^{a-1}(\Rmot{V}{j}/p)&\longrightarrow H^{a-1}(\Rmot{U}{j}/p)\\
 &\longrightarrow H^a(\Rmot[V(p)]{V}{j}/p)\\
 &\longrightarrow H^a(\Rmot{V}{j}/p)\longrightarrow H^a(\Rmot{U}{j}/p).
\end{align*}
By \eqref{eq:Val}, the first map is surjective and the last map injective whenever $a\leq j$. Both outside groups are zero when $a>j+1$. In the only remaining degree there is the explicit description
\[
 H^{j+1}(\Rmot[V(p)]{V}{j}/p)
 \simeq \operatorname{coker}\bigl(H^j(\Rmot{V}{j}/p)\to H^j(\Rmot{U}{j}/p)\bigr).
\] The negative-weight assertion follows from the negative-weight vanishing of absolute motivic cohomology.
\end{proof}

The two preceding calculations take place in different geometric settings. The following convergence estimates allow us to combine them in a directed limit. For this purpose a dimension bound on the finite-type neighbourhoods, not merely on the local rings, is convenient.

\begin{lemma}[Uniform convergence with support]\label{lem:convergence}
Fix a nonnegative integer $r$. On regular integral local models flat and essentially of finite type over $S$ with function-field transcendence degree $r$ over $\Q$, and with strict normal-crossing special fibre, the supported filtrations $\Filmot[Z]{\bullet}/p$ and $\Filbm[Z]{\bullet}/p$ are exhaustive. Their stages have connectivity tending to infinity with the filtration index, uniformly in the models. These assertions also hold after taking filtered direct limits of the homotopy groups of their exact couples along the morphisms of Lemma~\ref{lem:filtered}.
\end{lemma}
\begin{proof}
Set $D=r+1$. Each local model is the localization of a regular integral finite-type neighbourhood of dimension at most $D$ on which the reduced special fibre has strict normal crossings. Such neighbourhoods exist by spreading out the components of \eqref{eq:snc}, their regular intersections and their defining equations. For the absolute filtration, the connectivity estimate in Section~\ref{sec:inputs} gives $(j-D)$-connectivity. Taking the fibre of restriction to the generic fibre decreases connectivity by at most one; reduction modulo $p$ does not decrease it. Thus $(j-D-1)$ is a uniform lower bound for the supported $\Filmot{j}/p$.

We give the bound on the other tower before localizing, so that completeness need not be assumed to commute with filtered colimits. The tower $f_j\KGL_S$ on $S$ is complete. Indeed, the suspension spectra of smooth schemes of finite presentation over $S$, with all Tate suspensions, form compact generators of $\SH(S)$. By the adjunction for smooth pullback and the Bott equivalences, sections against any such generator of $f_j\KGL_S$ have connectivity tending to infinity as $j$ increases, by \cite[Corollary 9.5]{BEM} applied to the smooth scheme. They therefore detect a zero inverse limit. This is the same completeness argument as \cite[Lemma 3.4]{Taylor}. Applying the right adjoint $f^!$, taking sections, and taking fibres preserves this inverse limit. Reduction modulo $p$, a finite cofiber operation in a stable category, also preserves limits. Thus the supported Borel--Moore tower is complete on the finite-type neighbourhoods.

On such a neighbourhood, the calculation \eqref{eq:intersections} is valid for smooth strata over $\Fp$ instead of their local rings. In \eqref{eq:GL}, Zariski cohomological dimension is at most $D$. Hence a $c$-fold intersection contributes cohomology in degrees at most $j+c+D$, or at most $j+1+D$ after the shift $[c-1]$. The finite union calculation therefore gives
\[
 \gr^j\!\operatorname{Fil}_{\mathrm{BM},Z}/p \text{ is }(j-1-D)\text{-connective}.
\]
For $N>j$, the quotient of stage $j$ by stage $N$ is an iterated extension of these graded terms, so it has the same lower connectivity bound. Completeness identifies stage $j$ with the inverse limit of the quotients as $N\to\infty$. Writing $\Filbm[Z]{j}/\Filbm[Z]{N}$ for the cofiber of the transition, the inverse-limit exact sequence in homotopy is
\[
\begin{split}
0\longrightarrow \varprojlim_N^1\pi_{t+1}((\Filbm[Z]{j}/\Filbm[Z]{N})/p)
 &\longrightarrow\pi_t(\Filbm[Z]{j}/p)\\
 &\longrightarrow\varprojlim_N\pi_t((\Filbm[Z]{j}/\Filbm[Z]{N})/p)\longrightarrow0.
\end{split}
\]
A sequential inverse limit therefore loses at most one degree of connectivity. We obtain the uniform bound $(j-2-D)$ for $\Filbm[Z]{j}/p$.

To prove exhaustiveness on a finite-type neighbourhood, use the adjunction
\[
 \RHom_{\SH(X)}(\one_X,f^!f_j\KGL_S)
 \simeq\RHom_{\SH(S)}(f_!\one_X,f_j\KGL_S).
\]
The quasi-projective neighbourhood admits a factorization $X\xrightarrow{i}P\xrightarrow{q}S$ with $i$ closed and $q$ smooth. For the complementary open immersion $u:P\setminus X\hookrightarrow P$, localization gives
\[
 u_!\one_{P\setminus X}\longrightarrow\one_P\longrightarrow i_*\one_X.
\]
The unit is compact on these schemes, and $u_!=u_\sharp$ preserves compact objects because its right adjoint $u^*$ preserves filtered colimits. Thus $i_*\one_X$ is compact. Smooth purity identifies $q_!$ with $q_\sharp\Sigma^{-T_{P/S}}$, where $\Sigma^{-T_{P/S}}$ is the inverse Thom suspension and $q_\sharp$ is left adjoint to $q^*$. Both functors preserve compactness. This proves compactness of $f_!\one_X=q_!i_*\one_X$. The same proof applies to the generic open.

Consequently sections commute with the exhaustive colimit of the tower of $\KGL_S$ on both schemes. Filtered colimits of spectra commute with fibres, so the supported tower is exhaustive as well. The absolute supported tower has zero graded terms for $j<0$ by negative-weight vanishing, and the Borel--Moore supported tower has the same property by \eqref{eq:intersections}. Thus stage $j=0$ recovers the supported total spectra. The connectivity bounds persist under localization and under the direct limits of homotopy groups in the assertion. In each homotopy degree and its adjacent degrees, the stages above a uniform finite index vanish. This proves convergence of the resulting exact couples.
\end{proof}

\section{Comparison after passage to a henselian valuation ring}\label{sec:val}

\begin{theorem}[Comparison in a valuation limit]\label{thm:val}
Let $R_0\subset R_1\subset\cdots$ be a sequence of regular local arithmetic rings flat and essentially of finite type over $S$, with strict normal-crossing special fibre, and with local injective transition maps obtained by localization of \'etale morphisms or projective birational morphisms between regular schemes. Suppose their fraction fields all have transcendence degree $r$ over $\Q$, and their union $V$ is a henselian valuation ring of mixed characteristic $(0,p)$. Then for all integers $j,a$ the comparison induces an isomorphism
\begin{equation}\label{eq:limitcomp}
 \colim_i H^a(\Rmot{R_i}{j}/p)\xrightarrow{\sim}
 \colim_i H^a(\Rbm{R_i}{j}/p).
\end{equation}
\end{theorem}
\begin{proof}
Write $Z_i=V(p)\subset\Spec R_i$. Take the exact couples of the supported filtrations $\Filmot[Z_i]{\bullet}/p$ and $\Filbm[Z_i]{\bullet}/p$. For clarity, the exact couple of the absolute filtration is obtained from the long exact sequences
\begin{align*}
 \pi_t(\Filmot[Z_i]{j+1}(R_i)/p)&\longrightarrow
 \pi_t(\Filmot[Z_i]{j}(R_i)/p)\\
 &\longrightarrow H^{2j-t}(\Rmot[Z_i]{R_i}{j}/p)\\
 &\longrightarrow \pi_{t-1}(\Filmot[Z_i]{j+1}(R_i)/p).
\end{align*}
The Borel--Moore exact couple has the same form, with the normalized Borel--Moore filtration and cohomology in place of their absolute counterparts. For each transition the maps and compatibilities of Lemma~\ref{lem:filtered} induce maps of exact couples. A direct limit of exact couples of abelian groups is exact. The resulting spectral sequences have first pages indexed by weight $j$ and homotopy degree $t$ as follows:
\begin{align*}
 E_{1,\A^1}^{j,t}&=\colim_i H^{2j-t}(\Rmot[Z_i]{R_i}{j}/p),\\
 E_{1,\mathrm{BM}}^{j,t}&=\colim_i H^{2j-t}(\Rbm[Z_i]{R_i}{j}/p).
\end{align*}
Their differentials of length $s\geq1$ have bidegree $(s,-1)$. This indexing follows from the connecting map of the cofiber sequence of successive stages. The convergence of both spectral sequences to the direct limits of the homotopy groups of the supported total spectra is justified by Lemma~\ref{lem:convergence}. Explicitly, in each degree the finite filtrations by images of the stages commute with the filtered direct limit, and their graded groups are the limiting-page terms.

By Proposition~\ref{prop:BMconc}, the second spectral sequence has terms only when $2j-t=j+1$, that is, $t=j-1$. By continuity of absolute motivic cohomology, exactness of filtered direct limits, and Proposition~\ref{prop:Valconc}, the first spectral sequence has the same property. Indeed its supported complex in weight $j$ is the fibre in \eqref{eq:valfiber}, because $\colim_iR_i[1/p]=V[1/p]$.

Every differential in either sequence is zero. Indeed, a differential of length $s\geq1$ from the only nonzero row at weight $j$ must have the form
\[
 d_s:E_s^{j,j-1}\longrightarrow E_s^{j+s,j-2}=0,
 \qquad j-2\ne j+s-1.
\]
The only possible incoming differential would be
\[
 d_s:E_s^{j-s,j}\longrightarrow E_s^{j,j-1},
\]
but $j\ne j-s-1$, so its source is zero. Thus each sequence degenerates on its first page. For any fixed total homotopy degree $t$, at most one filtration weight, $j=t+1$, contributes to the abutment. The underlying supported total spectra are identified by the purity equivalence for $\KGL$ in Lemma~\ref{lem:filtered}. Their maps commute with the maps on the filtrations. The induced comparison of colimit abutments is therefore an isomorphism. More explicitly, write $K_Z(R_i)=\fib(K(R_i)\to K(R_i[1/p]))$. Since the finite abutment filtration has just one possibly nonzero graded group in degree $t$, the comparison fits into
\[
\begin{CD}
 E_{1,\A^1}^{t+1,t} @>>> E_{1,\mathrm{BM}}^{t+1,t}\\
 @V{\sim}VV @VV{\sim}V\\
 \colim_i\pi_t(K_{Z_i}(R_i)/p) @>{\sim}>>
 \colim_i\pi_t(K_{Z_i}(R_i)/p).
\end{CD}
\]
The lower arrow is the total comparison using the $K$-theoretic purity identification, with the respective transition maps. The upper arrow is an isomorphism, and all other first-page comparisons in that degree are maps between zero groups.

This proves \eqref{eq:limitcomp} for the supported groups. For the generic opens, the structural morphism is essentially smooth over $\Q$, so the corresponding comparisons are equivalences by smooth purity. The long exact localization sequences, after taking the filtered direct limits, prove \eqref{eq:limitcomp} for the unrestricted complexes as well.
\end{proof}

\begin{remark}
The proof compares the exact couples directly; it neither requires a filtered $G$-theory on $V$ nor identifies the limit with any version of ordinary Chow groups on a non-Noetherian valuation ring. It also avoids asserting completeness of an arbitrary filtered colimit of complete towers. The uniform bounds and the single possible graded group in a given degree are essential.
\end{remark}

\section{Birational descent and local detection}\label{sec:descent}

We now return the comparison to Noetherian regular local rings. Fix $p,r$ and $j$. On a regular model $X$ flat over $S$, let
\[
 D_j(X)=\cofib(\gamma_{X,j}:\Rmot{X}{j}\to \Rbm{X}{j}),\qquad
 D_{j,p}(X)=D_j(X)/p.
\]
This defect is the spectrum of sections of the cofiber of the purity transformation with the normalization of \eqref{eq:Bdef}. On the small Nisnevich site of $X$, the same formula on \'etale schemes defines a sheaf of spectra, since the transformation is compatible with smooth base change. The stalk at a point is evaluated at its henselian local ring, or equivalently by the colimit over pointed \'etale neighbourhoods of that point. No assertion of cdh descent for this defect on arbitrary schemes is needed.

\begin{lemma}[Birational trace]\label{lem:trace}
If $g:Y\to X$ is projective birational between integral regular flat arithmetic schemes, then the map
\[
 H^a(D_{j,p}(X))\longrightarrow H^a(D_{j,p}(Y))
\]
induced by pullback on the absolute theory and lci Gysin pullback on the Borel--Moore theory is injective for every $a$. The same holds for integral coefficients.
\end{lemma}
\begin{proof}
The morphism $g$ is lci of virtual relative dimension zero. Its cohomological Gysin pushforward on absolute motivic cohomology and the proper counit on normalized Borel--Moore cohomology commute with the comparison by transitivity of fundamental classes. They give a map of the comparison arrows in the reverse direction. On absolute cohomology the projection formula gives
\[
 g_{\mathrm{Gys}}(g^*\alpha)=\alpha\,g_{\mathrm{Gys}}(1_Y).
\]
The class $g_{\mathrm{Gys}}(1_Y)$ belongs to $H^{0,0}(X)=\Z$. Its restriction to the generic point is $1$ because the generic fibre of $g$ is an isomorphism. Thus the composite on absolute cohomology is the identity.

On the Borel--Moore side put $M=f^!\HZ_S(j-r)[-2r]$, a module over $\HZ_X$. The composite on $M$ is the unit, the lci transformation, and the proper counit
\[
 M\longrightarrow g_*g^*M\longrightarrow g_*g^!M\longrightarrow M.
\]
The middle transformation is induced by the oriented fundamental class $g^*\HZ_X\to g^!\HZ_X$ and the module map $g^*M\otimes_{g^*\HZ_X}g^!\HZ_X\to g^!M$. By the proper projection formula and the counit, the displayed composite is $M\otimes_{\HZ_X}(-)$ applied to
\[
 \HZ_X\longrightarrow g_*g^*\HZ_X
 \longrightarrow g_*g^!\HZ_X\longrightarrow\HZ_X.
\]
This last composite represents the class $g_{\mathrm{Gys}}(1_Y)=1$, so the Borel--Moore composite is also the identity. Both composites on the terms of the comparison map are therefore equivalences. Passing to cofibers gives an equivalence on the composite for the defect, hence injectivity on cohomology in the forward direction. The commutativities used here are homotopies of the individual comparison arrows, as in Remark~\ref{rem:coherence}. Reduction modulo $p$ preserves these equivalences \cite[\S\S2.5 and~4.2]{DJK}.
\end{proof}

\begin{theorem}[Integral comparison on regular arithmetic models]\label{thm:compare}
Under Hypothesis~\ref{hyp:res}, the comparison $\Rmot{R}{j}\to \Rbm{R}{j}$ is an equivalence for every regular local ring $R$ flat and essentially of finite type over $S$, and every weight $j$.
\end{theorem}
\begin{proof}
We first work modulo $p$ on normal-crossing models. Negative weights give zero for both complexes by Proposition~\ref{prop:BMconc}, localization and the generic-fibre comparison, so it suffices to fix $j\geq0$. Suppose there is a nonzero defect. Fix the function-field transcendence degree $r$ of a counterexample and allow all regular integral local normal-crossing models with this transcendence degree over $\Q$.

There is a uniform lower cohomological bound on these defects. The absolute finite-coefficient complexes are nonnegative by the bound recalled in Section~\ref{sub:finite}. The Borel--Moore complexes are nonnegative by Proposition~\ref{prop:BMconc} and generic-fibre purity. The cofiber therefore has no cohomology in degrees less than $-1$. Choose a smallest integer $a$ with a nonzero defect on one of these local models, and among the models with a nonzero defect in degree $a$, choose one of least local dimension $d$. Let it be $R_0$, and fix $0\ne\alpha_0\in H^a(D_{j,p}(R_0))$. A counterexample has nonempty special fibre because the comparison on the generic fibre is an equivalence.

\emph{Detection at local points.} Let $Y$ be a regular integral normal-crossing model of dimension at most $d$ with the given function-field transcendence degree. For a point $y\in Y$, let $(U,u)$ range over pointed Nisnevich neighbourhoods: $U\to Y$ is \'etale and the designated point $u$ over $y$ has $\kappa(u)=\kappa(y)$. The stalk of the degree-$b$ cohomology sheaf of the defect is
\[
 \mathcal H^b(D_{j,p})_y
 =\colim_{(U,u)} H^b(D_{j,p}(\mathcal O_{U,u})).
\]
Each local ring occurring here is regular, has normal-crossing special fibre, and has the prescribed function-field transcendence degree. It follows that these stalks vanish for $b<a$. Each group below degree $a$ is zero by minimality. The hypercohomology spectral sequence is
\[
 E_2^{u,v}=H^u_{\mathrm{Nis}}(Y,\mathcal H^v(D_{j,p}))
 \Longrightarrow H^{u+v}(D_{j,p}(Y)).
\]
Since $u\geq0$ and $\mathcal H^v(D_{j,p})=0$ for $v<a$, the only possible contribution to total degree $a$ is $(u,v)=(0,a)$, and no differential can reach or leave it. Thus
\[
 H^a(D_{j,p}(Y))\simeq H^0_{\mathrm{Nis}}(Y,\mathcal H^a(D_{j,p})).
\] The sites in question have finite cohomological dimension, so there is no convergence ambiguity. Every nonzero class in this group has a nonzero germ at some point $y$. The dimension of $\mathcal O_{Y,y}$ must be at least $d$, by minimality of $d$ applied to the pointed \'etale local neighbourhoods. It is thus exactly $d$. In particular $y$ is closed. On the local scheme $\Spec R_0$, the class has nonzero germ at the closed point; hence it survives all pointed Nisnevich neighbourhoods there. The same conclusion holds on any later local model of dimension $d$ on which the chosen class is nonzero.

\emph{Adjoining a fraction or its inverse.} Suppose $R_i$ is such a local model with persistent nonzero class $\alpha_i$. Given $u\in\operatorname{Frac}(R_i)^\times$, consider the graph closure of the rational map
\[
 \Spec R_i\dashrightarrow \Pj^1_{R_i},\qquad [u:1].
\]
The two standard affine charts of $\Pj^1$ are precisely the charts on which $u$ or $u^{-1}$ is regular. It is integral and projective birational over $\Spec R_i$. Hypothesis~\ref{hyp:res} gives a projective regular resolution with strict normal-crossing special fibre, denoted $Y$. One may apply the embedded resolution statement to the union of the singular locus and the special fibre of the graph. If $g:Y\to\Spec R_i$ denotes the resulting projective birational morphism, Lemma~\ref{lem:trace} gives
\[
 H^a(D_{j,p}(R_i))\hookrightarrow H^a(D_{j,p}(Y)),\qquad
 \alpha_i\longmapsto g^*\alpha_i\ne0.
\] The dimension formula for a projective birational morphism over the excellent $d$-dimensional local base gives $\dim Y\leq d$. The detection argument selects a closed point $y$ with nonzero henselian germ of the class. Properness implies that $y$ lies over the closed point of $\Spec R_i$. Set $R_{i+1}=\mathcal O_{Y,y}$. This is a local extension dominating $R_i$, of dimension $d$, regular, and with the required special fibre. Its class $\alpha_{i+1}$ is nonzero. Since $Y$ maps to $\Pj^1_{R_i}$, either $u$ or $u^{-1}$ is regular at $y$.

\emph{Lifting a simple residue root.} Let $F(T)\in R_i[T]$ be monic and suppose $\bar F(\bar t)=0$, $\bar F'(\bar t)\ne0$ in the residue field $k_i$. The corresponding pointed \'etale neighbourhood is obtained from
\[
 R_i[T,1/F'(T)]/(F(T))
\]
by choosing the residue-field-preserving point $T=\bar t$ and localizing there. Localizing at the chosen point gives an injective local map to a regular local normal-crossing ring of the same dimension and transcendence degree. The simple root lifts there. The detection assertion shows that the class remains nonzero, since its germ in the henselization of $R_i$ is nonzero. The new fraction field may be a finite extension of the previous one, which does not change its transcendence degree.

\emph{Construction of the limit.} All the local rings essentially of finite type over $\Z$ are countable. Thus the tasks of adjoining a fraction or its inverse and of lifting a specified simple residue root are countable at each stage. Enumerate the tasks as each ring is constructed, and schedule them by the diagonal enumeration of pairs consisting of a stage and a task number. This ensures that each task which arises is eventually performed; a task can be omitted if its requirement is already satisfied. The resulting sequence has local injective transition maps and nonzero compatible classes $\alpha_i$. Its union $V$ is a local domain. Every nonzero element of $\operatorname{Frac}V$ is a fraction from one of the rings. Hence the first type of task gives
\[
 \operatorname{Frac}(V)^\times=\bigcup_i\operatorname{Frac}(R_i)^\times,
 \qquad u\in V\text{ or }u^{-1}\in V\quad (u\ne0).
\]
This is the valuation-ring condition. Every monic polynomial with a specified simple residue root over $V$ descends to some stage, because its coefficients and a representative of the root involve finitely many elements. The second type of task makes $V$ henselian. The maps are local and preserve characteristic zero with residue characteristic $p$. All the models have the same function-field transcendence degree.

The constructed sequence and its union satisfy
\[
 R_0\hookrightarrow R_1\hookrightarrow R_2\hookrightarrow\cdots,
 \qquad V=\colim_iR_i.
\]
Moreover, $V$ has residue characteristic $p$ and each class $\alpha_i$ is the image of $\alpha_0$ and is nonzero. Theorem~\ref{thm:val} now applies to the sequence. Its conclusion, together with the long exact sequences of the comparison maps and exactness of filtered colimits, gives
\[
 \colim_i H^a(D_{j,p}(R_i))=0.
\]
But a class in a directed colimit of abelian groups is zero exactly when it becomes zero at some subsequent stage. Our chosen class remains nonzero at every stage. This is a contradiction. The mod-$p$ comparison is therefore an equivalence on every regular local normal-crossing model.

\emph{Removal of the boundary condition.} For an arbitrary regular local $R$ in the theorem, choose a projective birational regular model $Y\to\Spec R$ with strict normal-crossing special fibre by Hypothesis~\ref{hyp:res}. The preceding result applies at all local rings of $Y$, and on their pointed \'etale neighbourhoods, so the defect on $Y$ vanishes by Nisnevich descent. Lemma~\ref{lem:trace} shows that the defect on $R$ vanishes. This proves the comparison modulo $p$ in all degrees.

\emph{Integral coefficients.} Jin's purity theorem gives the comparison with $p$ inverted on finite-type regular arithmetic neighbourhoods over $S$. On each such neighbourhood, the absolute sections are maps out of the compact unit and the Borel--Moore sections are maps out of the compact object $f_!\one_X$, by the argument in Lemma~\ref{lem:convergence}. In both cases, inverting $p$ on coefficients therefore inverts $p$ on sections. Passing to the local ring by continuity gives $D_j(R)[1/p]=0$ \cite[Theorem~1.4 and Corollary~1.5]{Jin}.

Since $D_j(R)/p=0$, the exact triangle
\[
 D_j(R)\xrightarrow{p}D_j(R)\longrightarrow D_j(R)/p
\]
shows that multiplication by $p$ is an equivalence. Consequently the localization map is an equivalence,
\[
 D_j(R)\simeq D_j(R)[1/p]\simeq0.
\] This proves the integral comparison.
\end{proof}

\section{The geometric diagonal and the Lazard ring}\label{sec:finish}

We use the comparison just established only in the degrees needed for the geometric diagonal. To make the proof independent of any assertion about identifying higher Chow complexes over general regular arithmetic schemes, we give a direct generation argument for the Borel--Moore group.

\begin{lemma}[Generation of the Borel--Moore diagonal]\label{lem:gen}
Let $X=\Spec R$, with $R$ flat, regular local and essentially of finite type over $S$. Assume projective regular resolution of its integral cycle supports. For every $j>0$, $H^{2j}(\Rbm{X}{j})$ is generated by the normalized fundamental classes pushed forward from projective regular resolutions of integral closed subschemes of codimension $j$.
\end{lemma}
\begin{proof}
For $c\geq0$, let $F^c$ be the filtered colimit of $\Rbm[Z]{X}{j}$ over closed subsets $Z\subset X$ of codimension at least $c$, using inclusions of supports. These spectra give a decreasing filtration with $F^0=\Rbm{X}{j}$ and $F^{d+1}=0$, where $d=\dim R$. By the localization triangles for supports and excision, the successive quotient $\cofib(F^{c+1}\to F^c)$ is a sum over the codimension-$c$ points $x$ of the spectra of sections with support at $x$, computed by shrinking to open neighbourhoods of $x$. This is the usual coniveau construction (filtration by codimension of support). More explicitly, each closed subset of codimension at least $c$ has finitely many components of codimension $c$; remove their pairwise intersections and all higher-codimension components, then apply localization on the disjoint remaining components. Further shrinking removes any proper closed subset of those components, giving the stated direct sum after taking the colimit. This argument uses only localization and excision of the six operations.

At such a point $x$, take the closure of $x$ and shrink it to a regular dense open neighbourhood of its generic point, removing the other part from the ambient scheme. If the closure is horizontal (not contained in $V(p)$), invert $p$ as well. Its structural morphism is then essentially smooth over $\Q$ of dimension $r-c$. If the closure is vertical, it is essentially smooth over $\Fp$ of dimension $r+1-c$. In the vertical case the closed-point inclusion into $S$ is pure by integral Dedekind purity; in the horizontal case use the generic open immersion and smooth purity. In both cases, with $W$ a sufficiently small regular open in the closure and $f_W:W\to S$ its structural map, the normalization is
\[
 f_W^!\HZ_S(j-r)[-2r]\simeq\HZ_W(j-c)[-2c].
\]
The equality of shifts follows from virtual relative dimension $r-c$, including the vertical case where the closed point of $S$ contributes relative dimension $-1$. The same normalization as \eqref{eq:intersections} gives the contribution of $x$ in degree $2j$ as
\[
 H^{2(j-c),j-c}(k(x)).
\]
Over a field this is zero unless $c=j$, and is $\Z$ if $c=j$. Here negative weights vanish, while the positive diagonal of motivic cohomology of a field vanishes by classical motivic cohomology (or its comparison with the field's higher Chow complex). Thus the degree-$2j$ groups of the successive quotients vanish except at $c=j$. The localization long exact sequences for the filtration include the maps
\[
 H^{2j}(F^{c+1})\longrightarrow H^{2j}(F^c)
 \longrightarrow \bigoplus_{x\in X^{(c)}} H^{2(j-c),j-c}(\kappa(x)),
\]
where $X^{(c)}$ is the set of points of codimension $c$. Since $F^{d+1}=0$, the exact sequences for $c>j$ give $H^{2j}(F^{j+1})=0$ by descending induction. The sequence at $c=j$ gives an injection, and the sequences for $c<j$ give a surjection.
\[
 H^{2j}(F^j)\hookrightarrow \bigoplus_{x\in X^{(j)}}\Z,
 \qquad H^{2j}(F^j)\twoheadrightarrow H^{2j}(F^0).
\] If $j>d$, all successive groups vanish and the asserted group is zero.

For $c=j$, every basis element of the indicated sum of copies of $\Z$ lifts to a supported fundamental class. Indeed, if $W_0$ is the closure of $x$, choose a projective regular birational resolution $W\to W_0$. Its composite $g:W\to X$ is lci of virtual relative dimension $-j$. Apply the structural fundamental-class transformation on $W$ to the unit and use the proper counit along $W\to W_0$ to obtain a class with support in $W_0$ in degree $2j$ of the normalized complex. The shift is determined by $\operatorname{vdim}(fg)=r-j$. At the generic point of $W_0$ the resolution is an isomorphism and the structural transformation is a purity equivalence, so this class restricts to $1\in H^{0,0}(k(x))$. It has zero components at the other codimension-$j$ points. This constructs the lift of every basis element. The finite filtration now proves the generation statement.
\end{proof}

\begin{corollary}[Vanishing of the absolute diagonal]\label{cor:diagonal}
Under Hypothesis~\ref{hyp:res}, for every regular local ring $R$ essentially of finite type over $\Z$,
\[
 H^{2j,j}(R)=0\qquad(j>0).
\]
\end{corollary}
\begin{proof}
In mixed characteristic $(0,p)$, apply Theorem~\ref{thm:compare} and Lemma~\ref{lem:gen}. By transitivity of fundamental classes and proper pushforward, the image under $\gamma_{X,j}$ of the cohomological Gysin class $g_{\mathrm{Gys}}(1_W)$ is the Borel--Moore fundamental class in Lemma~\ref{lem:gen}, after forgetting support. This is exactly the defining compatibility of the comparison, and does not assume purity for $g$. Theorem~\ref{thm:move} makes this class zero in absolute motivic cohomology. Since the comparison is an equivalence and these images generate, the required group is zero.

In equal characteristic the essentially finite-type regular local scheme is essentially smooth over its perfect prime field. Classical motivic cohomology identifies its positive diagonal with Chow groups, which vanish by the classical equal-characteristic results, or by Theorem~\ref{thm:CF} and Hypothesis~\ref{hyp:res}. This covers both equal characteristic zero and equal positive characteristic.
\end{proof}

\begin{proof}[Proof of Theorem~\ref{thm:V}]
Let $R$ be an arbitrary regular local ring. Popescu expresses it as a filtered direct limit of regular local rings essentially of finite type over $\Z$,
\[
 R=\colim_\lambda R_\lambda.
\]
The approximation applies in equal and mixed characteristic \cite[Theorems~1.3(2) and~3.8]{Popescu}. The schemes $\Spec R_\lambda$ form an inverse system with affine transition morphisms. Since $\HZ$ is absolute and motivic spheres are compact, continuity for these morphisms gives, for every $j>0$,
\begin{equation}\label{eq:diagonal-continuity}
 H^{2j,j}(R)\simeq\colim_\lambda H^{2j,j}(R_\lambda)=0.
\end{equation}
Here the final equality is Corollary~\ref{cor:diagonal}. The continuity isomorphism computes maps from $\Sigma^{-2j,-j}\one_R$ to $\HZ_R$ by pulling back both objects from the stages $\Spec R_\lambda$ \cite[Definition~2.5 and Example~2.6(1)]{CDcontinuity}.

We can now compute the slices over $R$ itself. By \eqref{eq:sliceMGL}, for $q\geq0$ we have
\[
 \pi_{2n,n}(s_q\MGL_R)
 \simeq L_q\otimes_\Z H^{2(q-n),q-n}(R).
\]
Negative-weight vanishing and \eqref{eq:diagonal-continuity} give
\[
 \pi_{2n,n}(s_q\MGL_R)\simeq
 \begin{cases}
 L_n & \text{if }q=n\geq0,\\
 0 & \text{otherwise}.
 \end{cases}
\]
The first case uses $H^{0,0}(R)=\Z$. The Krull dimension of $R$ is finite since $R$ is Noetherian local. Thus \eqref{eq:MGLconvergence} gives $\pi_{2n,n}(f_q\MGL_R)=0$ for large $q$. Whenever $\pi_{2n,n}(s_q\MGL_R)=0$, the long exact sequence of the covers gives a surjection
\[
 \pi_{2n,n}(f_{q+1}\MGL_R)\twoheadrightarrow\pi_{2n,n}(f_q\MGL_R).
\]
Descending from large $q$ gives $\pi_{2n,n}(f_0\MGL_R)=0$ if $n<0$, and $\pi_{2n,n}(f_{n+1}\MGL_R)=0$ if $n\geq0$. Since $\MGL_R$ is effective, $f_0\MGL_R\simeq\MGL_R$. For $0\leq q<n$, both $\pi_{2n,n}(s_q\MGL_R)$ and $\pi_{2n+1,n}(s_q\MGL_R)$ vanish because the motivic weight $q-n$ is negative. Thus the maps from $f_{q+1}$ to $f_q$ give isomorphisms in bidegree $(2n,n)$ for $q<n$. The map from $f_n$ to $s_n$ consequently gives an injection
\[
 \pi_{2n,n}(\MGL_R)\simeq\pi_{2n,n}(f_n\MGL_R)
 \hookrightarrow\pi_{2n,n}(s_n\MGL_R)\simeq L_n
 \qquad(n\geq0).
\]

Let $k$ be the residue field of $R$. The same negative-weight vanishing for $q<n$ gives the corresponding edge map over $k$. Pullback preserves the effective subcategories, so it gives maps of the towers compatible with their edge maps. We obtain the square
\[
\begin{CD}
 \pi_{2n,n}(\MGL_R) @>>> \pi_{2n,n}(s_n\MGL_R)\\
 @VVV @VV{\sim}V\\
 \pi_{2n,n}(\MGL_k) @>>> \pi_{2n,n}(s_n\MGL_k).
\end{CD}
\]
The right vertical map is the identity on $L_n$ under \eqref{eq:sliceMGL}, since $H^{0,0}(R)\to H^{0,0}(k)$ sends $1$ to $1$. The upper edge map is injective, so the left vertical map is injective. By naturality of the orientation, the composite
\[
 L_n\longrightarrow\pi_{2n,n}(\MGL_R)\longrightarrow\pi_{2n,n}(\MGL_k)
\]
is the coefficient isomorphism over the field $k$. Hence the restriction to $k$ is also surjective, and $L_n\to\pi_{2n,n}(\MGL_R)$ is an isomorphism for $n\geq0$. These maps are the components of the orientation homomorphism \eqref{eq:V}, which is therefore an isomorphism of graded rings \cite[Theorems~7.3 and~7.6]{BH}.
\end{proof}

\end{document}